\documentclass[11pt]{amsart}
\usepackage{amssymb,amsmath}
\usepackage[margin=1.10in]{geometry}
\usepackage{xcolor}
\usepackage{hyperref}
\definecolor{refblue}{HTML}{154C6A}
\hypersetup{colorlinks=true,linkcolor=refblue,citecolor=refblue,urlcolor=refblue,
  pdftitle={Failure of the Local Lifting Property for the Product of Two Free Groups},
  pdfauthor={Ma Yicen}}
\allowdisplaybreaks[1]
\newtheorem{theorem}{Theorem}
\newtheorem{corollary}[theorem]{Corollary}
\newtheorem{lemma}[theorem]{Lemma}
\newtheorem{proposition}[theorem]{Proposition}
\theoremstyle{remark}
\newtheorem{remark}[theorem]{Remark}
\newcommand{\F}{\mathbb F}
\newcommand{\C}{\mathbb C}
\newcommand{\Z}{\mathbb Z}
\newcommand{\HH}{\mathcal H}
\newcommand{\KK}{\mathcal K}
\newcommand{\MM}{\mathcal M}
\newcommand{\RR}{\mathcal R}
\newcommand{\Jset}{\mathcal J}
\newcommand{\tr}{\operatorname{Tr}}
\newcommand{\Ad}{\operatorname{Ad}}
\newcommand{\spn}{\operatorname{span}}
\newcommand{\avg}{\mathbb E}
\newcommand{\vntensor}{\mathbin{\bar\otimes}}
\newcommand{\proofdate}{19 November 2026}

\title[Local lifting for products of free groups]{Failure of the Local Lifting Property\\for the Product of Two Free Groups}
\author[Ma Yicen]{Ma Yicen\\\NoCaseChange{Proof completed on \proofdate}}
\date{}

\begin{document}
\begin{abstract}
We construct a sequence of quadruples of rational orthogonal matrices whose
cross commutators tend to zero in operator norm. Compressions of exactly
cross-commuting unitaries on arbitrary Hilbert spaces stay a fixed distance
from these quadruples in the normalized Schatten \(1\)-norm. The construction
uses two tensor-product diagonal bases, permutation spectral gaps, and
standard form. It follows that \(C^*(\F_2\times\F_2)\) fails the local
lifting property. The matrices give homomorphisms into a matrix-product norm
quotient and into each associated tracial ultraproduct, with no unital
completely positive lift on a fixed nine-dimensional operator system.
The proof was completed on \proofdate.
\end{abstract}
\maketitle

\section{Introduction}

Let \(A=C^*(\F_2\times\F_2)\) and write its canonical generators as
\(g=(u_1,u_2,v_1,v_2)\), where \([u_i,v_j]=0\) for \(i,j\in\{1,2\}\).
We use \([x,y]=xy-yx\) for the operator commutator. Recall that a unital
\(C^*\)-algebra has the local lifting property (LLP) if, for every unital
completely positive map into a quotient of a unital \(C^*\)-algebra, the
restriction to each finite-dimensional operator subsystem admits a unital
completely positive lift. Ozawa's dilation criterion \cite[Lemma~5]{Ozawa}
characterizes the LLP of \(A\) by the existence of approximately matching
compressions of exact cross-commuting unitaries for every finite-dimensional
asymptotically cross-commuting sequence. The criterion allows infinite-dimensional
dilations. The question is also recorded in \cite[Question~1.6]{FW}.

For a finite-dimensional Hilbert space \(H\), \(\tau_H\) denotes its
normalized matrix trace. Write \(\|x\|_{1,H}=\tau_H(|x|)\). For
\(T:H\to K\) with \(K\) arbitrary, put
\(\|T\|_{2,H}^2=\tau_H(T^*T)\).

\begin{theorem}\label{th:main}
Put \(p=33\), \(L=65\), and \(\alpha=1/(8\cdot1288^2)\).
For every integer \(k\ge2\) there is a tuple
\(X^{(k)}=(U_1,U_2,V_1,V_2)\) of real orthogonal matrices with rational
entries, acting on a finite-dimensional Hilbert space \(H_k\), such that
\[
 [U_1,V_1]=[U_1,V_2]=[U_2,V_1]=0,\qquad
 \|[U_2,V_2]\|=\frac{4k}{k^2+1}.
\]
For every isometry \(W:H_k\to K\) and every tuple
\(\widehat X=(\widehat U_1,\widehat U_2,\widehat V_1,\widehat V_2)\)
of unitaries on \(K\) with \([\widehat U_i,\widehat V_j]=0\) for all \(i,j\),
\begin{align}
 \max_\ell\|W^*\widehat X_\ell W-X^{(k)}_\ell\|
     &\ge \frac{\alpha^2}{2L^2}, \label{eq:opgap}\\
 \max_\ell\|W^*\widehat X_\ell W-X^{(k)}_\ell\|_{1,H_k}
     &\ge \frac{\alpha^2}{2L^2p^2}. \label{eq:tracegap}
\end{align}
\end{theorem}

\begin{corollary}\label{cor:main}
The full group \(C^*\)-algebra \(C^*(\F_2\times\F_2)\) fails the LLP.
More precisely, the tuples in Theorem~\ref{th:main} define a unital
\(*\)-homomorphism into \(\prod_k B(H_k)/\bigoplus_k B(H_k)\) and, for
each free ultrafilter \(\omega\), into \(\prod_\omega(B(H_k),\tau_{H_k})\).
Neither restriction to the nine-dimensional operator system
\begin{equation}
 E=\spn\{1,u_1,u_1^*,u_2,u_2^*,v_1,v_1^*,v_2,v_2^*\}\subset A
 \label{eq:system}
\end{equation}
lifts to a unital completely positive map into \(\prod_k B(H_k)\).
\end{corollary}

The proof presented here was obtained independently.

An earlier version was publicly deposited on Zenodo on 19 November 2026
\cite{Ma}.\footnote{The earlier version was deposited on Zenodo
because the author had reached the arXiv submission limit at the time.}
Subsequent arXiv preprints by Roydor and Ioana establish the same conclusion
\cite{Roydor,IoanaLLP}.

\section{Permutations and tensor-product matrices}

\begin{lemma}\label{lem:perm}
Let \(F\) be a nonempty finite set with the uniform probability measure.
There are \(q=32\) permutations \((\pi_b)_{b=1}^q\) of \(F\) such that
for all Hilbert-space-valued \(f\) on \(F\),
\begin{equation}
 \sum_{b=1}^q\|f-f\circ\pi_b^{-1}\|_2^2
     \ge \frac{1}{4q}\|f-\avg_F f\|_2^2.
 \label{eq:poincare}
\end{equation}
In particular, if every displacement on the left is at most
\(\gamma\) in norm, then \(\|f-\avg_F f\|_2\le b_0\gamma\) with \(b_0=64\).
\end{lemma}

\begin{proof}
Set \(M=|F|\) and suppose \(M\ge2\). Take independent uniform permutations.
For \(1\le d\le M/2\) set \(r=\lfloor 3d/2\rfloor\). The probability that
there is a \(d\)-element subset \(B\) for which
\(B\cup\bigcup_b \pi_b B\) is contained in an \(r\)-element subset is at most
\[
 \binom Md\binom Mr(r/M)^{qd}
 \le \left[(eM/d)^{5/2}(3d/(2M))^q\right]^d
 \le \left[(2e)^{5/2}(3/4)^q\right]^d .
\]
The base in the last expression is less than \(1/2\), so the sum over
all such \(d\) is less than one. Choose the permutations so that no such
pair of subsets exists. They satisfy
\(\sum_b|\pi_b B\setminus B|\ge |B|/2\) whenever \(|B|\le M/2\).

For \(u\ge0\) supported on at most half of \(F\), integrate the last
inequality for \(B=\{u^2>t\}\) over \(t\ge0\) to obtain
\[
 \sum_{b,x}|u(x)^2-u(\pi_b x)^2|\ \ge\ \sum_x u(x)^2 .
\]
Cauchy--Schwarz bounds the left-hand side by the product of
\(\big(\sum_{b,x}|u(x)-u(\pi_bx)|^2\big)^{1/2}\) and
\(\big(4q\sum_x u(x)^2\big)^{1/2}\).
For real \(f\), subtract a median and apply this estimate to the positive
and negative parts. Their squared displacements add to at most the
squared displacement of \(f\), and the mean minimizes squared distance to
constants. This proves \eqref{eq:poincare} for real functions.
Apply it to coordinates in the finite-dimensional real span of the values of
a Hilbert-space-valued \(f\). The case \(M=1\) is immediate.
\end{proof}

Fix \(k\ge2\), let \(n=k^2\), and set \(I=\{1,\ldots,n\}\),
\(\Jset=\{0,1\}\times\mathcal P(I)\) and \(H_b=(\C^2)^{\otimes n}\).
On one tensor factor use
\[
 Z=\begin{pmatrix}1&0\\0&-1\end{pmatrix},\qquad
 Z'=cZ+s\begin{pmatrix}0&1\\1&0\end{pmatrix},\qquad
 c=\frac{k^2-1}{k^2+1},\quad s=\frac{2k}{k^2+1}.
\]
These are real symmetric unitaries. For \(S\subseteq I\), let
\(Z_S=\prod_{i\in S}Z_i\), where \(Z_i\) acts as \(Z\) at \(i\)
and as the identity elsewhere. Define \(Z'_S\) using \(Z'\), and put
\(B_{(0,S)}=Z_S,\ B_{(1,S)}=Z'_S\).
In particular
\begin{equation}
 c^{2n}\le \exp\big(-4k^2/(k^2+1)\big)<1/2.
 \label{eq:angle}
\end{equation}

Choose permutations \((\pi_b)_{b=1}^q\) of \(I\) and
\((\sigma_b)_{b=1}^q\) of \(\Jset\) using Lemma~\ref{lem:perm}. If these sets
are given fixed orderings, one may choose the lexicographically first
tuples satisfying the expansion condition in its proof. On
\(\HH=\ell^2(I)\otimes H_b\otimes\ell^2(\Jset)\) put
\begin{align*}
 P_b&=P_{\pi_b}\otimes1\otimes1,\qquad
 Q_b=1\otimes1\otimes P_{\sigma_b},\\
 C&=\sum_i e_{ii}\otimes Z_i\otimes1,\qquad
 V=\sum_j1\otimes B_j\otimes e_{jj},
\end{align*}
where \(P_\pi e_i=e_{\pi(i)}\) and \(e_{ii}\) is the projection onto the
indicated coordinate. The left family is \((P_1,\ldots,P_q,C)\) and the right
family is \((Q_1,\ldots,Q_q,V)\). Each \(P_b\) commutes with every right
generator, and each \(Q_b\) commutes with every left generator. The
\((i,j)\)-block of \([C,V]\) is \([Z_i,B_j]\). It vanishes unless
\(j=(1,S)\) and \(i\in S\), in which case its norm is
\(\|[Z,Z']\|=2s\). Thus the maximum cross commutator norm is exactly \(2s\).

\section{A coefficient estimate}

Write \(\mathcal S_2\) for \(B(H_b)\) as a Hilbert space with inner product
\(\langle x,y\rangle=\tau_{H_b}(x^*y)\). Let \(L_x\) denote left
multiplication by \(x\), and let \(\Ad_x(y)=xyx^*\) for unitary \(x\).
For any Hilbert space \(\KK\), consider fields \(\eta=(\eta_{ij})\) in
\(\KK\otimes\mathcal S_2\) with norm squared \(\avg_{i,j}\|\eta_{ij}\|^2\).

\begin{lemma}\label{lem:field}
Let \(T_1,\ldots,T_q\) be arbitrary unitaries on \(\KK\). Define unitaries
\[
 (\mathsf P_b\eta)_{ij}=(T_b\otimes1)\eta_{\pi_b^{-1}i,j},\qquad
 (\mathsf Q_b\eta)_{ij}=\eta_{i,\sigma_b^{-1}j},\qquad
 (\mathsf D\eta)_{ij}=(1\otimes\Ad_{B_j})\eta_{ij}.
\]
Suppose \(\|\eta\|=1\) and all displacements
\(\|\mathsf P_b\eta-\eta\|\), \(\|\mathsf Q_b\eta-\eta\|\) and
\(\|\mathsf D\eta-\eta\|\) are at most \(\gamma\). For every contraction
\(T\) on \(\KK\), the operator
\((\mathsf M_T\eta)_{ij}=(T\otimes L_{Z_i})\eta_{ij}\) satisfies
\[
       |\langle\eta,\mathsf M_T\eta\rangle|\le1288\gamma .
\]
\end{lemma}

\begin{proof}
Let \(z_i=\avg_j\eta_{ij}\), viewed as a field constant in \(j\).
Lemma~\ref{lem:perm} on \(\Jset\) gives \(\|\eta-z\|\le b_0\gamma\).
By unitarity of \(\mathsf D\),
\(\|\mathsf Dz-z\|\le B_0\gamma\), where \(B_0=1+2b_0=129\).
Let \(E_0,E_1\) be the Hilbert-space projections on
\(\spn\{Z_S:S\subseteq I\}\) and \(\spn\{Z'_S:S\subseteq I\}\)
in \(\mathcal S_2\), tensored with the identity on coefficients.
Averaging \(\Ad_{Z_S}\) or \(\Ad_{Z'_S}\) over all subsets gives the
corresponding projection. Each family is a group of diagonal sign operators
in its own basis and its commutant consists of the diagonal matrices in
that basis. For a unitary group action, the average squared displacement
is twice the squared distance to its invariant subspace. The two halves
of \(\Jset\) have equal weight, giving the identity
\[
     \|\mathsf Dz-z\|^2=\|(1-E_0)z\|^2+\|(1-E_1)z\|^2 .
\]
Put \(w=E_0 z\). Then \(\|w\|\le1\),
\(\|\eta-w\|\le (b_0+B_0)\gamma\), and
\(\|(1-E_1)w\|\le2B_0\gamma\).

The families \((Z_S)_S\) and \((Z'_S)_S\) are orthonormal, with cross
inner products \(\langle Z'_T,Z_S\rangle=\mathbf1_{S=T}c^{|S|}\).
This follows by taking the product of single-factor traces. Write
\(w_i=\sum_S w_{i,S}\otimes Z_S\).
By concavity of \(x\mapsto 1-c^{2x}\) and \eqref{eq:angle},
\begin{align*}
 \|(1-E_1)w\|^2 &=\avg_i\sum_S(1-c^{2|S|})\|w_{i,S}\|^2,\\
 \nu:=\avg_i\sum_S\frac{|S|}{n}\|w_{i,S}\|^2
   &\le 2\|(1-E_1)w\|^2\le 8B_0^2\gamma^2 .
\end{align*}

Both \(j\)-averaging and \(E_0\) commute with \(\mathsf P_b\), hence
\(\|\mathsf P_bw-w\|\le\gamma\). For \(f_{i,S}=\|w_{i,S}\|\),
the reverse triangle inequality and the unitarity of \(T_b\) show that
\(\|f-f\circ\pi_b^{-1}\|_{L^2(I;\ell^2(\mathcal P(I)))}\le\gamma\).
Put \(\bar f_S=\avg_i f_{i,S}\). Lemma~\ref{lem:perm} gives
\(\|f-\bar f\|\le b_0\gamma\) in that same Hilbert space. Write
\(\Pi\) for the projection onto entries with \(i\in S\). By Jensen's inequality,
\[
 \|\Pi\bar f\|^2=\sum_S\frac{|S|}{n}\bar f_S^2\le\nu ,
 \qquad
 \|\Pi w\|=\|\Pi f\|\le b_0\gamma+\sqrt{\nu}\le(b_0+3B_0)\gamma .
\]
On the \(E_0\)-fields, left multiplication by \(Z_i\) sends
\(Z_S\) to \(Z_{S\triangle\{i\}}\). Thus \(\mathsf M_T\) interchanges the
two subspaces selected by \(\Pi\) and \(1-\Pi\). By contractivity,
\[
 |\langle w,\mathsf M_T w\rangle|
       \le 2\|\Pi w\|\|(1-\Pi)w\|
       \le 2(b_0+3B_0)\gamma .
\]
Replacing \(w\) by \(\eta\) changes the inner product in absolute value
by at most \(2(b_0+B_0)\gamma\). The sum of the two bounds is \(1288\gamma\).
\end{proof}

\section{The obstruction in an arbitrary Hilbert space}

\begin{proposition}\label{prop:raw}
Let \(W:\HH\to K\) be an isometry and let \(\widehat G\) be a unitary
on \(K\) for each generator \(G\) of the two families. If the two families
of hatted unitaries commute across the families, then
\[
             a:=\max_G\|\widehat G W-WG\|_{2,\HH}\ge\alpha .
\]
\end{proposition}

\begin{proof}
In \(\HH\otimes\overline{\HH}\) put
\(\Omega=(\dim\HH)^{-1/2}\sum_e e\otimes\bar e\), using the reference tensor
basis, and set \(\zeta=(W\otimes1)\Omega\). For any \(G\) in the two
families, \((G\otimes\bar G)\Omega=\Omega\). Writing
\(A_G=\widehat G\otimes\bar G\), we have
\begin{equation}
 \|A_G\zeta-\zeta\|
   =\|\widehat G W G^*-W\|_{2,\HH}
   =\|\widehat G W-WG\|_{2,\HH}\le a .
 \label{eq:vec}
\end{equation}

Let \(N=\{\widehat P_b,\widehat C:1\le b\le q\}''\subseteq B(K)\).
The right-family unitaries lie in \(N'\). Inside \(B(K\otimes\overline{\HH})\)
consider the von Neumann algebra
\[
 \MM=N\vntensor\ell^\infty(I)\vntensor B(\overline{H_b})\vntensor\ell^\infty(\Jset).
\]
The \(\ell^\infty\) factors act diagonally on their reference coordinates.
Let \(\varphi\) be the restriction of the vector state of \(\zeta\) to \(\MM\).
Every \(A_G\) normalizes \(\MM\). Indeed, the left hatted unitaries act
by inner automorphisms of \(N\), and the right hatted unitaries act trivially
on \(N\) by conjugation. On the reference space the permutation matrices
permute the corresponding labels and \(C,V\) act within the blocks.
All reference matrices have real entries. Let
\(\beta_G=\Ad_{A_G}|_{\MM}\). The functional
\(\varphi\circ\beta_G^{-1}\) is the vector state of \(A_G\zeta\) restricted
to \(\MM\). The difference of the vector states of two unit vectors is
bounded in norm by twice their vector distance, by expanding the difference
on the unit ball. Hence \eqref{eq:vec} gives
\(\|\varphi\circ\beta_G^{-1}-\varphi\|_{\MM_*}\le 2a\).

Let \(\eta\) be the unique representing unit vector for \(\varphi\)
in the natural positive cone in the standard form of \(\MM\). For
each \(\beta_G\), its standard implementation \(U_{\beta_G}\) maps
\(\eta\) to the representing vector of \(\varphi\circ\beta_G^{-1}\).
By the Araki--Powers--St{\o}rmer inequality for normal positive
functionals in standard form \cite[\S2]{OT},
\begin{equation}
 \|U_{\beta_G}\eta-\eta\|\le \sqrt{2a}.
 \label{eq:cone}
\end{equation}
Standard form exists for any von Neumann algebra and the implementing
unitary is uniquely determined by preservation of the natural cone and
modular conjugation \cite[Theorem~2.3]{Haagerup}.

For clarity, identify the standard Hilbert space of \(\MM\) with fields
on \(I\times\Jset\) with values in \(L^2(N)\otimes\mathcal S_2\).
This follows from the finite direct sum of the matrix amplifications
of \(N\) \cite[Proposition~2.5]{OT}, using uniform probability on the labels
and the normalized trace on \(B(\overline{H_b})\).
Write \(\lambda_N\) for the left representation of \(N\), and
\(J_N\) for its modular conjugation. The left representation at each
block sends \(x\otimes y\) to \(\lambda_N(x)\otimes L_y\).
The implementations used in \eqref{eq:cone} are as follows.
\begin{itemize}
\item For \(P_b\), the reference label \(i\) is permuted by \(\pi_b\)
  and the standard implementation on \(L^2(N)\) is
  \(T_b=\lambda_N(\widehat P_b)J_N\lambda_N(\widehat P_b)J_N\).
  It is independent of both labels.
\item For \(Q_b\), only the label \(j\) is permuted by \(\sigma_b\).
\item For \(V\), the implementation at \((i,j)\) is
  \(1\otimes\Ad_{B_j}\).
\end{itemize}
In fact, each permutation reindexes identical standard forms in a finite
direct sum. For an inner automorphism \(\Ad_u\) in standard form its
implementation is \(uJuJ\): this unitary implements \(\Ad_u\), commutes
with \(J\), and it and its inverse preserve the natural cone. On
\(\mathcal S_2\) the modular conjugation is \(y\mapsto y^*\), so the
formula gives \(y\mapsto B_jyB_j^*\) on each block for \(V\).
These identifications and \eqref{eq:cone} give all the displacement
hypotheses of Lemma~\ref{lem:field} with \(\gamma=\sqrt{2a}\).

The unitary \(A_C=\widehat C\otimes\bar C\) belongs to \(\MM\) because
\(\widehat C\in N\) and \(\bar C\) is diagonal in the labels with block
\(Z_i\). Its left representation is \(\mathsf M_T\) from
Lemma~\ref{lem:field} with \(T=\lambda_N(\widehat C)\).
The representing vector \(\eta\)
therefore satisfies
\[
 \varphi(A_C)=\langle\eta,\mathsf M_T\eta\rangle
             =\langle\zeta,A_C\zeta\rangle .
\]
Together with \eqref{eq:vec} and Lemma~\ref{lem:field} this yields
\[
 1-\frac{a^2}{2}\le\operatorname{Re}\varphi(A_C)
      \le|\varphi(A_C)|\le1288\sqrt{2a}.
\]
For \(a\le1\), the left-hand side is at least \(1/2\), so
\(a\ge 1/(8\cdot1288^2)\). For \(a>1\) the same lower bound is immediate.
\end{proof}

\section{Two generators on each side}

\begin{proof}[Proof of Theorem~\ref{th:main}]
Index the \(p=q+1\) left and right generators on \(\HH\) by
\((L_b)_{b=0}^{p-1}\) and \((R_b)_{b=0}^{p-1}\), in the orders given in
Section~2. On
\(H_k=\ell^2(\Z/p)\otimes\HH\otimes\ell^2(\Z/p)\) define
\begin{align*}
 U_1&=S\otimes1\otimes1,& U_2&=\sum_b e_{bb}\otimes L_b\otimes1,\\
 V_1&=1\otimes1\otimes S,& V_2&=\sum_b 1\otimes R_b\otimes e_{bb},
\end{align*}
where \(Se_j=e_{j+1\ \mathrm{mod}\ p}\). These matrices have rational
entries and are real orthogonal. The sole possibly nonzero cross
commutator is \([U_2,V_2]\), the block sum of \([L_b,R_{b'}]\). Its norm
is \(2s=4k/(k^2+1)\).

Write \(J:\HH\to H_k\) for the isometric inclusion with both outer labels
zero. The words \(U_1^{-b}U_2U_1^b\) and \(V_1^{-b}V_2V_1^b\)
leave this corner invariant and restrict to \(L_b\) and \(R_b\),
respectively. Their lengths are at most \(2(p-1)+1=L\). Applying the same
words to \(\widehat X\) produces two exactly cross-commuting families.

For a generator \(G\) of the four-tuple with hatted unitary \(\widehat G\),
let \(M_G=W^*\widehat G W-G\) and \(D_G=\widehat G W-WG\).
Direct expansion yields
\[
 D_G^*D_G=-G^*M_G-M_G^*G,\qquad
 \|D_G\|^2\le2\|M_G\|,\qquad
 \|D_G\|_{2,H_k}^2\le2\|M_G\|_{1,H_k}.
\]
The last bound follows by taking the normalized trace and using trace
duality against the unitary \(G^*\). An inverse letter has the same
intertwining error in either norm, because its error operator is
\(-\widehat G^*D_GG^*\). A word of length \(\ell\) has error at most
\(\ell\) times the maximum single-letter error by telescoping and
unitary invariance. In operator norm, restriction to \(J\HH\) is
contractive, and the rectangular normalized Hilbert--Schmidt norm on
\(\HH\) is bounded by the operator norm. For rectangular Hilbert--Schmidt
norm on \(H_k\) the corresponding estimate is
\[
           \|D J\|_{2,\HH}\le
         \sqrt{\frac{\dim H_k}{\dim\HH}}\,\|D\|_{2,H_k}
         =p\,\|D\|_{2,H_k},
\]
since \(\tr(J^*D^*DJ)\le\tr(D^*D)\). By Proposition~\ref{prop:raw}
with the isometry \(WJ\), some decoded word has rectangular normalized
Hilbert--Schmidt error at least \(\alpha\). Applying the two estimates to
that word yields \eqref{eq:opgap} and \eqref{eq:tracegap}, respectively.
\end{proof}

\section{Nonliftable homomorphisms}

\begin{proof}[Proof of Corollary~\ref{cor:main}]
Write \(B=\prod_k B(H_k)\), let \(I_0=\bigoplus_k B(H_k)\) be the
norm-null ideal, and let
\(I_\omega=\{(x_k)\in B:\lim_\omega\|x_k\|_{2,H_k}=0\}\).
The normalized Hilbert--Schmidt norm is invariant under adjoints and
bounded above by the operator norm. Left or right multiplication
by a bounded sequence multiplies that norm by at most the supremum of
the operator norms of its entries. Thus \(I_\omega\) is a norm-closed
two-sided ideal containing \(I_0\).
In each quotient, the images of the four sequences of matrices in
Theorem~\ref{th:main} are unitaries commuting across the two families,
since the cross commutator sequences belong to \(I_0\).
By the universal property of \(A\) they define unital
\(*\)-homomorphisms \(\Phi_0:A\to B/I_0\) and \(\Phi_\omega:A\to B/I_\omega\).
The nine elements in \eqref{eq:system} are linearly independent by the
left regular representation.

For \(I\in\{I_0,I_\omega\}\), let \(q_I:B\to B/I\) be the quotient map.
Suppose that \(\theta:E\to B\) is a unital completely positive lift of
the corresponding restriction. Write \(\theta_k:E\to B(H_k)\) for its
coordinate maps. By Arveson's extension theorem \cite{Arveson}, each
\(\theta_k\) extends to a unital completely positive map
\(\psi_k:A\to B(H_k)\). Stinespring's theorem \cite{Stinespring}
gives a unital representation \(\rho_k:A\to B(K_k)\) and an isometry
\(W_k:H_k\to K_k\) with \(\psi_k(x)=W_k^*\rho_k(x)W_k\).
Because \(\rho_k\) is a representation of \(A\), its generator images
are unitaries with exact cross-commutation on \(K_k\).

Write \(g_\ell\) for the four coordinates of \(g\) in the introduction.
The lift equation says
\(q_I(\theta(g_\ell))=q_I((X^{(k)}_\ell)_k)\) for each \(\ell\).
Since \(\psi_k\) agrees with \(\theta_k\) on \(E\), this means
\[
   \bigl(W_k^*\rho_k(g_\ell)W_k-X^{(k)}_\ell\bigr)_k\in I
   \qquad(1\le \ell\le 4).
\]
For \(I=I_0\) the maximum of the four operator norm errors tends to zero,
contradicting \eqref{eq:opgap}. For \(I=I_\omega\) the maximum of the four
normalized Hilbert--Schmidt errors tends to zero along \(\omega\).
The normalized Schatten \(1\)-norm is bounded by the normalized
Hilbert--Schmidt norm, so \eqref{eq:tracegap} gives a contradiction in
this case as well. The homomorphism into \(B/I_0\) therefore witnesses
failure of the LLP.
\end{proof}

\begin{remark}
Trace-preserving unital embeddings \(B(H_k)\subset\RR\) into the
hyperfinite \(\mathrm{II}_1\) factor give a corresponding homomorphism
into \(\RR^\omega\). Any unital completely positive lift on \(E\) into
\(\ell^\infty(\mathbb N,\RR)\) would yield a lift for \(\Phi_\omega|_E\)
by composing each coordinate with the trace-preserving conditional
expectation onto \(B(H_k)\). These expectations are contractive for
the trace \(2\)-norm.
\end{remark}

\begin{remark}
Since \(C^*(\F_2)\) has the LLP and
\(C^*(\F_2\times\F_2)=C^*(\F_2)\otimes_{\max} C^*(\F_2)\),
Corollary~\ref{cor:main} gives a failure of permanence of the LLP under
maximal tensor products. By \cite[Corollary~7.6]{ES},
\(\operatorname{Ext}(C^*(\F_2\times\F_2))\) is not a group.
\end{remark}

\section*{Use of generative AI}

ChatGPT assisted in preparing the earlier manuscript and in checking the
proof and editing this revision.

\end{document}